\documentclass[11pt,twoside,reqno,a4paper]{amsart}
\usepackage[margin=2.5cm]{geometry}
\usepackage{microtype}
\usepackage{mathtools,amssymb}
\usepackage[shortlabels]{enumitem}
\usepackage{xcolor}
\IfFormatAtLeastTF{2026-06-01}{}{\usepackage{aliascnt}}
\usepackage[nocompress]{cite}
\usepackage[allcolors=black,colorlinks=true]{hyperref}
\usepackage[capitalize,noabbrev,nameinlink]{cleveref}

\numberwithin{equation}{section}
\allowdisplaybreaks

\newcommand{\newsharedtheorem}[3]{%
  \IfFormatAtLeastTF{2026-06-01}{%
    \newtheorem{#1}[theorem]{#2}%
  }{%
    \newaliascnt{#1}{theorem}%
    \newtheorem{#1}[#1]{#2}%
    \aliascntresetthe{#1}%
  }%
  \crefname{#1}{#2}{#3}%
  \Crefname{#1}{#2}{#3}%
}
\makeatletter
\IfFormatAtLeastT{2026-06-01}{%
  \let\cref@orig@resetby\cref@resetby
  \def\cref@resetby#1#2{%
    \@ifundefined{alias@ctr@#1}{\cref@orig@resetby{#1}{#2}}{%
      \edef\cref@alias@target{\csname alias@ctr@#1\endcsname}%
      \expandafter\cref@orig@resetby\expandafter{\cref@alias@target}{#2}}}%
}
\makeatother

\theoremstyle{plain}
\newtheorem{theorem}{Theorem}[section]
\crefname{theorem}{Theorem}{Theorems}
\Crefname{theorem}{Theorem}{Theorems}
\newsharedtheorem{corollary}{Corollary}{Corollaries}
\newsharedtheorem{proposition}{Proposition}{Propositions}
\newsharedtheorem{lemma}{Lemma}{Lemmas}
\newsharedtheorem{conjecture}{Conjecture}{Conjectures}
\newsharedtheorem{claim}{Claim}{Claims}
\newtheorem*{claim*}{Claim}

\theoremstyle{definition}
\newsharedtheorem{definition}{Definition}{Definitions}
\newsharedtheorem{example}{Example}{Examples}
\newsharedtheorem{question}{Question}{Questions}

\theoremstyle{remark}
\newsharedtheorem{remark}{Remark}{Remarks}

\newcommand{\bbN}{\mathbb{N}}

\newcommand{\bbR}{\mathbb{R}}

\newcommand{\cH}{\mathcal{H}}
\newcommand{\cA}{\mathcal{A}}
\newcommand{\cP}{\mathcal{P}}

\newcommand{\eps}{\varepsilon}

\renewcommand{\le}{\leqslant}
\renewcommand{\leq}{\leqslant}
\renewcommand{\ge}{\geqslant}
\renewcommand{\geq}{\geqslant}

\newcommand{\dimH}{\dim_{\mathrm H}}
\newcommand{\dimB}{\dim_{\mathrm B}}
\DeclareMathOperator{\diam}{diam}
\DeclareMathOperator{\dist}{dist}

\renewcommand{\paragraph}[1]{\par\smallskip\noindent\textbf{#1}\enspace\ignorespaces}

\title{Arbitrary dimension drop of self-conformal attractors on the line}
\author{Sascha Troscheit}
\address{Department of Mathematics, Uppsala University, Box 524, 751 20 Uppsala, Sweden}
\email{sascha.troscheit@math.uu.se}
\subjclass[2020]{28A80, 37C45, 37E05}
\keywords{Self-conformal set, dimension drop, exact overlap, smooth perturbation}
\date{}

\begin{document}
\begin{abstract}
  We give a simple construction for self-conformal attractors on the line to exhibit a dimension drop.
  In particular, we show that given any
  $C^{1+\alpha}$ self-conformal set of Hausdorff dimension $0<s<1$ which is strongly separated, one
  can adjoin maps to the IFS so that it remains in $C^{1+\alpha}$ and so that for any $t_0>s$ and
  $\eps>0$ its attractor has
  Hausdorff dimension in $(s,s+\eps)$, exhibits no exact overlaps, and the topological
  pressure has its zero in $(t_0,t_0+\eps)$.
  The mechanisms to achieve these dimension drops without exact overlaps
  reduce to repeating maps with well-chosen bump functions.
  In higher dimensions we show that arbitrarily small smooth perturbations of diagonal
  self-affine systems can lead to dimension drops even under the strong separation condition
  and in the absence of exact overlaps in every coordinate projection.
\end{abstract}
\maketitle

\section{Introduction}\label{sec:introduction}
The exact overlaps conjecture (or dimension drop conjecture) for self-similar sets
was a problem that lay at the heart of fractal geometry. It remained open for decades and its
pursuit revealed
fascinating links between fractal geometry and dynamical
systems, ergodic theory, additive combinatorics, and number theory.

Restricting, for simplicity, to dimension one, let 
$\Phi=(f_1,\dots,f_N)$ be a finite (ordered) set of contracting similarities in $\bbR$, called an
iterated function system (IFS). By a classical result of Hutchinson~\cite{Hutchinson1981}, 
there exists a unique non-empty compact invariant set $K = \bigcup_i
f_i(K)$ called the attractor of the IFS $\Phi$. Its Hausdorff and box-counting
dimensions coincide~\cite{Falconer1989} and often equal the similarity dimension, the unique
solution $s$ to $\sum_i |f_i'(0)|^s = 1$.
The exact overlaps conjecture (loosely) states that the dimension of $K$ 
is equal to $\min\{1,s\}$ unless
there exists an exact overlap. That is, there exist
$f_{i_1} \circ \dots\circ f_{i_k} = f_{j_1} \circ \dots\circ f_{j_k}$
for two distinct words of length $k$.

Following several decades of progress (see
\cite{Pollicott1995,Hochman2014,Shmerkin2019,Varju2019,Rapaport2022,Rapaport2024b,Feng2025}
for some selected highlights, as well as the survey~\cite{Varju2025}), the conjecture was 
finally resolved for self-similar sets
(and measures) on the line in October 2026 by AI-assisted proofs. See
Kittle--Kogler~\cite[Theorem~1.1 and Corollary~1.2]{Kittle2026} for one
such proof.

While the self-similar dimension drop conjecture is now resolved in the positive, there is growing
interest in its generalisations for self-conformal sets, where the IFS consists of conformal
$C^{1+\alpha}$ contractions. Here, the role of the similarity dimension is taken over by the unique
zero of the topological pressure
\[
  P_{\Phi}(s) = \lim_{n\to\infty} \frac1n \log \sum_{i_1,\dots, i_n} \|(f_{i_1}\circ\dots\circ
  f_{i_n})'\|_{\infty}^{s}.
\]
The natural extension of the exact overlaps conjecture to self-conformal sets appears
in Baker~\cite[\S6]{Baker2019} and takes the following form.
\begin{conjecture}
  Let $\Phi$ be a self-conformal IFS with attractor $K\subset [0,1]$. If $\dimH K < \min\{1,s_0\}$,
  where $P_\Phi(s_0)=0$, then $\Phi$ has an exact overlap.
\end{conjecture}
However, the exact notion of \emph{exact overlap} becomes important here. It is easy to assume
that the right condition is $f_v = f_w$ for distinct finite words $v,w$ (writing $f_v = f_{v_1}\circ
\dots\circ f_{v_{|v|}}$), as in Baker's formulation. Equivalently,
$\sup_{x\in [0,1]}|f_v(x) - f_w(x)| = 0$ for some distinct
words $v,w$. 
However, for general self-conformal systems, two maps may agree on the entire attractor even though they differ on $[0,1]$. Taking the Cantor
middle third set with maps $x\mapsto x/3$ and $x\mapsto x/3+2/3$ as an example, we can add a third map $x\mapsto
x/3+b(x)$, where $b$ is a non-zero smooth bump function supported in $(\tfrac13,\tfrac23)$
with sufficiently small $C^1$ norm. The attractor is still the
Cantor middle third set, but the pressure overcounts the cylinders.
We refer the reader to \cite[Example~7.7]{Angelevska2020} for a more detailed example.

This obstacle can be overcome by defining exact overlaps with respect to the supremum over the
attractor only. For linear and, more generally, analytic IFSs, the coinciding of maps on
the attractor already implies equivalence on the whole interval, but for all other regularities,
this seems a more natural condition, see e.g.~\cite{Angelevska2020,Barany2021,Solomyak2024} for
further discussions on this.

Hence, we say that an IFS has an exact overlap if there exist two distinct
finite words $v,w$ such that 
\[
  \sup_{x\in K}|f_v(x) - f_w(x)| = 0.
\]

Equipped with this ``right'' notion of exact overlaps, the exact overlaps conjecture was resolved
positively for self-conformal sets with positive Hausdorff
measure by Angelevska, K\"aenm\"aki, and Troscheit~\cite[Theorem~4.3]{Angelevska2020}.
Later, 
B\'ar\'any, Simon, Kolossv\'ary, and Rams~\cite[Theorem~2.6]{Barany2021} showed that a generic
self-conformal IFS on the line (in the $C^{1+\alpha}$ topology) either satisfies the strong
separation condition, or fails the weak separation condition and has no exact overlaps.
Specialising to analytic IFSs, Rapaport recently
showed that the conjecture holds for real-analytic systems without a common
fixed point under the exponential separation condition (ESC)~\cite[Corollary~1.3]{Rapaport2024}.
This condition is typical (in the $C^2$ topology), see
B\'ar\'any, Kolossv\'ary, and Troscheit~\cite[Theorems~1.4 and~1.5]{Barany2025}, who also gave an
easy-to-check sufficient condition for the ESC to hold. These results have been extended to higher
dimensions, notably to holomorphic systems, by Feng and Rapaport~\cite{Feng2026} and
K\"aenm\"aki~\cite{Kaenmaki2026}.

The exact overlaps conjecture has received little attention outside of these regimes and, as we will
show below, fails by a simple mechanism even with the ``correct'' notion of exact overlaps.

\begin{theorem}\label{thm:main}
  Let $\Phi'=\{f_1,\dots,f_N\}$ be an IFS of strict $C^{1+\alpha}$ contractions on $[0,1]$
  with nowhere vanishing derivatives. Suppose that $\Phi'$ satisfies the strong separation
  condition and its attractor $K'$ has Hausdorff dimension $s\in(0,1)$. For every $t_0>s$
  and $\eps>0$, there is a finite self-conformal IFS $\Phi\supset\Phi'$ on $[0,1]$
  with attractor $K$ and the following properties.
  \begin{enumerate}
    \item $K'\subset K$ and $\Phi$ has no exact overlaps on $K$.
    \item The Hausdorff dimension $t$ of $K$ satisfies $s<t<\min\{s+\eps,1,t_0\}$ and
      $\cH^t(K)=0$.
    \item The zero of $P_\Phi$ lies in $(t_0,t_0+\eps)$.
    \item The added maps are smooth perturbations of a single concatenation of maps of $\Phi'$.
  \end{enumerate}
\end{theorem}
In particular, this means that the exact overlaps conjecture fails for self-conformal sets in
dimension one. Taking $\Phi'$ to consist of similarities, we obtain $C^\infty$ systems without
exact overlaps for which the Hausdorff dimension of the attractor is arbitrarily close to zero
while the zero of the topological pressure is arbitrarily large.
\begin{corollary}\label{cor:approximate-dimension}
  Let $0<s<1$ and $t_0>s$. For any $\eps>0$ there exists a self-conformal IFS $\Phi$ of contractions
  on $[0,1]$ with no exact overlaps such that its attractor $K$ has dimension $\dimH K\in(s, s+\eps)$
  and the zero of $P_\Phi$ lies in $(t_0,t_0+\eps)$.
  The maps can be taken of any smoothness at least $C^{1+\alpha}$ and up to $C^\infty$, but not
  analytic.
\end{corollary}

When this article was first written, it was still unknown whether the exact overlaps conjecture
holds for self-similar sets in $\bbR^d$ for $d\geq2$. 
So, too, was it not known whether general analytic self-conformal sets in higher dimensions satisfy the
exact overlaps conjecture.
Since then, LLMs have generated purported proofs of both conjectures.
At the time of this revision, no human-curated versions exist\footnote{Together
  with various colleagues, I am currently trying to understand how the dual attractor construction
  of~\cite{Barany2025} can be used to understand the argument
  in the analytic self-conformal case which is not conjugate to self-similar. Readers who would like to know
more are welcome to contact me.}.
The present article shows that, even on the line, the assumption of analyticity cannot in general
be weakened to $C^\infty$ regularity. Assuming that the LLM outputs are correct, this closes the
remaining gap for the exact overlaps conjecture for general self-conformal maps.

\begin{remark}
  We remark that the perturbations we use heavily rely on the non-analyticity of the maps and 
  the geometry of the line.
  In the self-conformal setting of $\bbR^d$ with $d\ge2$, the maps must be conformal on a connected open 
  neighbourhood of the
  attractor~\cite[\S3]{Angelevska2020}. In the plane, two conformal maps agreeing on a nonempty
  open set agree throughout the domain by the identity
  theorem. For $d\geq3$, Liouville's theorem gives the same obstruction and the exact overlaps
  conjecture cannot be resolved by these local perturbations.
\end{remark}

\begin{remark}
  Without the assumption of conformality, the ideas in the proofs do transfer to higher dimensions.
  The bump functions can be chosen in much the same way to avoid exact overlaps while not increasing
  the na\"ive covering bounds by much. However, the dimension theory of $C^{1+\eps}$ invariant sets in higher
  dimensions is not well understood and the generic correspondence of the dimension of the attractor
  and the zero of the above pressure no longer holds. In certain settings the size of the
  derivatives can be replaced by analogues of Falconer's singular value function.
  We give examples in \cref{thm:diagonal-perturbation}.
\end{remark}

\begin{remark}
  Finally, we note that it is not too difficult (but cumbersome) to adjust the bump functions in this article to
  construct an attractor $K$ that has Hausdorff dimension exactly $s$ and pressure zero exactly at $t_0$,
  given any $s\in (0,1)$ and $t_0>s$.
  We do not give a proof here as it would become an exercise in book-keeping that involves adding
  extra linear maps that can be used to ``tune'' the system to any such dimensions.
  The accompanying Lean development~\cite{Troscheit2026Palomar} contains a machine proof based on
  perturbing a linear system with smooth bump functions.
\end{remark}

\subsection{Smooth perturbations of diagonal self-affine systems}\label{sec:diagonal-results}
Omitting the restriction to conformal systems, the perturbation idea lends itself to higher
dimensional systems such as perturbations of self-affine systems. Recall that a self-affine set is
the attractor $K\subseteq \bbR^d$ of an iterated function system $\Phi=(f_i)_i$ of contracting maps
of the form $f_i(x) = A_i x+t_i$, where the $A_i$ are matrices with $\|A_i\|<1$.
For self-affine IFSs, the `correct' notion of pressure replaces the derivative bound
$\|f'_v\|_\infty^t$ by the singular value function
\[
  \phi^t(A_v)=
  \begin{cases}
    \sigma_1(A_v)\cdots\sigma_j(A_v)\,\sigma_{j+1}^{t-j}(A_v) & \text{if }0\le t<d,\quad j=\lfloor t\rfloor,\\
    |\det A_v|^{t/d} & \text{if }t\ge d,
  \end{cases}
\]
where $A_v=A_{v_1}\dots A_{v_{|v|}}$ and $\sigma_1(A_v)\ge\dots\ge\sigma_d(A_v)$ are its
singular values. More generally, for an IFS $\Psi=(g_i)_i$ of smooth contractions with
non-singular derivatives the appropriate notion of pressure is
\[
  P_\Psi(t)=\lim_{n\to\infty}\frac1n\log\sum_{|w|=n}\sup_{x\in K_\Psi}\phi^t(Dg_w(x)),
\]
cf.~\cite[(2.17)]{Li2026} for the planar case.
We refer the reader to \cite{Barany2023} for more background on the dimension theory of self-affine
sets.

Much like in the one-dimensional self-similar case, 
the dimension of its attractor $K_\Phi$ is
expected to be $\dimH K_\Phi=\min\{d,s_0\}$, where $s_0$ is the zero of the singular value pressure.
For self-affine systems with invertible diagonal matrices $A_i$, the affine analogue of the
exact overlaps conjecture states that this holds provided no coordinate projection has exact
overlaps and for each pair of coordinates some map contracts them by different ratios.
This conjecture was recently proven by Rapaport for such diagonal systems,
see~\cite[Theorem~1.1]{Rapaport2026}.

The natural analogues of diagonal systems in the higher-dimensional $C^\infty$ setting are
those systems of smooth maps for which each projection $\pi_j f_i(x)$ onto the $j$-th coordinate
depends solely on the $j$-th component of the vector $x$.
The same perturbation also gives a dimension drop in this setting.
\begin{proposition}\label{thm:diagonal-perturbation}
  Let $d\ge2$ and $0<s<t_0<d$ with $t_0-s<d-1$. For every integer $k\ge1$ and all
  sufficiently small $\eps>0$, there exist a diagonal self-affine IFS $\Phi=(f_i)_{i=1}^N$
  and a diagonal $C^\infty$ IFS $\Psi=(g_i)_{i=1}^N$ on $[0,1]^d$ satisfying
  $\max_i\|f_i-g_i\|_{C^k}<\eps$.
  Both systems satisfy the strong separation condition and have no exact overlaps in any
  coordinate projection. The zeros $s_0(\Phi)$ and $s_0(\Psi)$ of their singular value
  pressures both lie in $(t_0,t_0+\eps)$ and
  \[
    s<\dimH K_\Psi<s+\eps<t_0<\dimH K_\Phi=s_0(\Phi)<t_0+\eps.
  \]
  The maps in $\Phi$ may be taken to have a common diagonal linear part with pairwise
  distinct contraction ratios.
\end{proposition}

We prove \cref{thm:diagonal-perturbation} in \cref{sec:diagonal}.

\begin{remark}\label{rem:planar-lift}
  As \cref{thm:diagonal-perturbation} shows, our perturbation argument also works in
  higher dimensions, even under the strong separation condition. In the plane we may
  further choose our perturbations sufficiently small to preserve uniform
  non-conformality. Li, Pan, Tong, and Xu~\cite[Theorem~D]{Li2026} recently showed that there is no
  dimension drop when the IFS is weakly irreducible.
  Thus, since our perturbed system satisfies $\dimH K_\Psi<s_0(\Psi)$, the perturbation must
  fail weak irreducibility.
\end{remark}

\subsection{The proof ideas and organisation}
Our proof has two ingredients. First, to increase the pressure we simply repeat maps for a long
enough cylinder. Choosing enough copies of sufficiently long
compositions gives a pressure zero in arbitrarily small intervals. Since the pressure only depends
on the maximal derivative of concatenations, one can show that the pressure zero varies continuously
for small enough perturbations of the maps with respect to the $C^1$ norm.
We will do this in \cref{sec:pressure}.

The second, more subtle, ingredient is to separate these new maps from the original map and from
one another to avoid exact overlaps. For this, we construct bump functions in an iterative way in
\cref{sec:construction}, taking them sufficiently small to preserve the pressure estimates
obtained in \cref{sec:pressure}. The point is that the pressure counts each copy in full,
whereas only the bumped parts need to be covered separately.

The construction of the bumps has a couple of intricate steps as we need to ensure that any bump
constructed at step $n$ does not eliminate the separation introduced in earlier steps, as well as
not to interfere in its own construction. The latter becomes an issue as we need to distinguish the maps
on the attractor itself, not just on its construction intervals, and a bump function must avoid periodic
points at its level of construction.
We give a covering bound in \cref{sec:covering} and complete the proof of \cref{thm:main}.

We remark here that smooth perturbation techniques are by no means new in the IFS context. 
For instance, Baker and Banaji~\cite{Baker2026} use smooth non-analytic perturbations
to construct self-conformal measures with arbitrarily slow Fourier decay. Algom, Ben Ovadia, Rodriguez
Hertz, and Shannon~\cite{Algom2024} use them to construct a smooth IFS whose generators have
a common constant derivative on the attractor and which admits no smooth conjugacy to a
self-similar system.

\paragraph{Acknowledgements.}
The main idea behind the perturbation was inspired by a talk at Institut Mittag-Leffler, when
Simon Baker was talking on~\cite{Baker2025}, where the dimension theory of bi-Lipschitz iterated
function systems is studied through a careful Moran-type construction. 
Apart from the inspiring talk, I also thank Simon for
helpful conversations about this result. 
Further thanks go to Bal\'azs B\'ar\'any, Istv\'an Kolossv\'ary, Alex Rutar, and Pablo Shmerkin for
discussion on the contents of this article.

\paragraph{Funding information.}
ST was supported by the Swedish Research Council (Vetenskapsr\aa{}det) grant 2026-06300 and the
Kungl.~Vetenskapsakademien (The Royal Swedish Academy of Sciences) research stipend MA2025-0070.
ST further acknowledges support by the Swedish Research Council under grant no.~2021-06594 while the
author was attending the Institut Mittag-Leffler in Djursholm, Sweden during the semester
\emph{Interactions between fractal geometry, harmonic analysis, and dynamical systems} in autumn
2026.

\paragraph{AI statement.}
As mentioned above, the idea of using perturbations arose from seeing other local distortion
estimates for iterated function systems. Believing my idea to be too simple to work, I used LLMs to check my
(informal) argument, which confirmed the correctness of the result.
My initial and informal argument only allowed $C^1$ perturbations and failed for smooth
perturbations.
The LLM suggested a different construction, which was hard to read and follow. However, with the
knowledge that the result was (probably) correct, I constructed the argument in this note for
perturbing general $C^{1+\alpha}$ attractors, rather than giving a single counterexample to the
exact overlaps conjecture.
Apart from manually checking references for similar constructions, I also
used LLMs to search the literature I may have missed about this observation. LLMs were used 
for copy editing this note.
LLMs were also used to proofread the argument at various stages and used heavily in auto-formalising
these results in Lean. Apart from spot checks, the author manually checked the
\texttt{Challenge.lean} file and ran Comparator on the Lean output. The Lean formalisation is registered
on Palomar~\cite{Troscheit2026Palomar}.

\section{Modifying the pressure}\label{sec:pressure}
Let $\Sigma$ be an alphabet with $N$ letters. We write $\Sigma^n$ for the set of words of length $n$,
$\Sigma^*=\bigcup_{n\ge0}\Sigma^n$ for the set of finite words, including the empty word, and
$\Sigma^{\bbN}$ for the set of infinite words.
We write $\sigma$ for the left shift on $\Sigma^*\cup \Sigma^{\bbN}$.

Let $\Phi=(f_i)_{i\in\Sigma}$ be a finite IFS of $C^{1+\alpha}$ contractions of $[0,1]$ with
nowhere vanishing derivatives. We write $D\ge1$ for the bounded distortion constant, i.e.~the
constant such that $\|f_w'\|_\infty\le D\inf_{[0,1]}|f_w'|$ for every non-empty
$w\in\Sigma^*$, cf.~\cite[(6.6)]{Angelevska2020}.

We prove that we can control the pressure zero to any arbitrary larger value by repeating one
composition finitely many times, and that this can be done in such a way that the functions may be
arbitrarily perturbed in a small $C^1$ neighbourhood.

\begin{lemma}\label{thm:repeated-word-pressure}
  Suppose that $P_\Phi(t_0)<0$ for some $t_0>0$, and let $\eps>0$. There exists a non-empty word
  $v\in\Sigma^*$, an integer $M\ge1$, and $\delta>0$ such that whenever $g_1,\dots,g_M$ are
  $C^1$ contractions of $[0,1]$ with $\|g_i-f_v\|_{C^1}\le\delta$, the IFS
  $\Psi=(f_1,\dots,f_N,g_1,\dots,g_M)$ satisfies
  \[
    P_\Psi(t_0)>0 \quad\text{and}\quad P_\Psi(t_0+\eps)<0.
  \]
\end{lemma}
\begin{proof}
  Since $P_\Phi(t_0+\eps)<0$, fix $k$ with
  $\sum_{w\in\Sigma^k}\|f_w'\|_\infty^{t_0+\eps}<1$. Write $r_v=\|f_v'\|_\infty$.
  Choose $v$ long enough such that, with
  $M=\lceil r_v^{-(t_0+\eps/2)}\rceil$,
  \begin{equation}\label{eq:wordChoice}
    M\left(\frac{r_v}{D}\right)^{t_0}>1 \quad\text{and}\quad
    \sum_{j=1}^k\binom{k}{j}N^{k-j}(M r_v^{t_0+\eps})^j
    < 1-\sum_{w\in\Sigma^k}\|f_w'\|_\infty^{t_0+\eps}.
  \end{equation}
  Such a choice is possible since $r_v\to0$ as $|v|\to\infty$, so that
  $M r_v^{t_0}\to\infty$ and $M r_v^{t_0+\eps}\to0$.

  We first prove the two pressure inequalities by letting $g_1=\cdots=g_M=f_v$ be the new maps in
  $\Psi$. Bounded distortion gives
  $M(\inf_{[0,1]}|f_v'|)^{t_0}\ge M(r_v/D)^{t_0}>1$. At level $k$, the words containing exactly
  $j$ new labels contribute at most $\binom{k}{j}N^{k-j}(M r_v^{t_0+\eps})^j$ to the pressure at
  $t_0+\eps$. Our choice of $v$ in \cref{eq:wordChoice} gives
  \begin{equation}\label{eq:pressureUpper}
    \sum_{(f_1,\ldots,f_k)\in\Psi^k}
      \|(f_1\circ\cdots\circ f_k)'\|_\infty^{t_0+\eps}
     \leq
    \sum_{w\in\Sigma^k}\|f_w'\|_\infty^{t_0+\eps}
    +
\sum_{j=1}^k\binom{k}{j}N^{k-j}(M r_v^{t_0+\eps})^j
      <1.
    \end{equation}
  For the lower bound on the pressure, we only sum over the new labels, which gives
  \begin{equation}\label{eq:pressureLower}
    e^{P_\Psi(t_0)}\ge\sum_{i=1}^M(\inf_{[0,1]}|g_i'|)^{t_0}>1.
  \end{equation}
  Both \cref{eq:pressureLower,eq:pressureUpper} depend continuously on the maps
  $g_1,\dots,g_M$ in $C^1$, so both inequalities persist for sufficiently small perturbations
  of the copies and we choose $\delta>0$ small enough so that both inequalities hold.
  In particular, $P_\Psi(t_0) > 0$ for the perturbed system and
  using submultiplicativity of $\|f_w'\|_\infty$ also gives $P_\Psi(t_0+\eps)<0$ for the perturbed
  system.
\end{proof}

\section{Bump functions and the dimension bound}\label{sec:bumps}
We now construct the bump functions by which we will perturb the additional copies of $f_v$. We
start by fixing some additional notation for this section.

Let $\Phi'$ and $K'$ be as in \cref{thm:main}, and write $\Sigma'=\{1,\dots,N\}$ for the original
alphabet. By strong separation, $P_{\Phi'}(s)=0$. We apply \cref{thm:repeated-word-pressure} to
$\Phi'$ with $t_0>s$, and label the $M$ copies of $f_v$ by the new labels $a_1,\dots,a_M$. 
For each new label $a_k$ we will construct a smooth function
$b_k(x)$ such that $\|b_k\|_{C^1}<\delta$ and set $f_{a_k}(x)=f_v(x)+b_k(x)$. 
Write $\Sigma=\Sigma'\cup\{a_1,\dots,a_M\}$ for the
full alphabet.

Fix $r>0$ and write $V=\{x\in[0,1]:\dist(x,K')\le r\}$ for the compact $r$ neighbourhood of $K'$.
By the strong separation property we can
take $r$ so small that the sets $f_i(V)$, $i\in\Sigma'$, are pairwise disjoint. Write
\begin{equation}\label{eq:difBounds}
  0<c_{\min}<\inf_{x\in [0,1]}\inf_{w\in \Sigma'\cup\{v\}}|f_w'(x)|\leq \sup_{x\in [0,1]}\sup_{w\in
  \Sigma'\cup\{v\}}|f_w'(x)|<c_{\max}<1
\end{equation}
for bounds on the derivatives of the original IFS and the repeated map. Each $f_i$ maps
$V$ into the closed $c_{\max}r$-neighbourhood of $K'$. Hence we may choose $0<\delta_0<\delta$
so that whenever the
copies agree with $f_v$ at the endpoints of $[0,1]$ and lie within the $\delta_0$ neighbourhood
of $f_v$ in $C^1$,
they map $[0,1]$ into itself by monotonicity, preserve $V$, satisfy the same derivative bounds in
\cref{eq:difBounds}, and
preserve the two pressure inequalities of \cref{thm:repeated-word-pressure}.

\subsection{Inductive construction of the bump functions}\label{sec:construction}
We now construct the bump functions which depend on an integer $L\geq2$ that we temporarily fix.
This $L$ can later be used to adjust the construction to any desired small error.

Enumerate the unordered pairs
\(\cP=\{\{w,u\}\colon w,u\in\Sigma^*,\,w\neq u\}\)
of distinct words
in $\Sigma^*$ by length and otherwise lexicographically.
We will modify all pairs by adding bump functions to eliminate exact overlaps. Note that, because
the original system satisfies the strong separation condition, we only need to consider
pairs for which, after cancelling the common prefix, at least one word starts with a letter in
$\cA:=\{a_1,\dots,a_M\}$.
For $j\in\cA$ we write $b_j^{(n)}(x)$ for the bump function added to copy $j$
at the $n$-th construction step. We set $b_j^{(n)}=0$ if this copy is unchanged at step $n$.
Then, 
\[
  f_{j}^{(n)}(x) = f_v(x) + \sum_{k=1}^n b_j^{(k)}(x)\quad\text{and}\quad f_{j}(x) = f_v(x) +
\sum_{k=1}^\infty b_j^{(k)}(x).
\]
\subsubsection{Base case}
We start the induction at $f_j^{(0)}=f_v$, with $j\in\cA$, for each copy of $f_v$, while 
for $i\in\Sigma'$ we have $f_i^{(n)}=f_i$ for every $n$ because of strong separation.

\subsubsection{Induction step}
At step $n$ in the construction, consider the $n$-th pair $\{u,w\}\in\cP$. 
If the two maps $f_u^{(n-1)},f_w^{(n-1)}$
already differ at some $x_n\in K'$, we set $f_u^{(n)}=f_u^{(n-1)}$ and $f_w^{(n)}=f_w^{(n-1)}$.
Otherwise the two maps agree on $K'$ and the words must differ in their first letter, since
cancelling a common first letter would give a shorter pair agreeing on $K'$, contrary to the
induction hypothesis.
One of the first letters must be in $\cA$ and we can, without loss of generality, assume $u_1=a_k$.
We will separate $f_{a_k}^{(n-1)}\circ f_{\sigma u}^{(n-1)}$ from $f_w^{(n-1)}$ by smoothly 
changing the value
of $f_{a_k}^{(n-1)}$ in a closed interval $U_n=[y_n-r_n,y_n+r_n]\subset(0,1)$ about
$y_n=f_{\sigma u}^{(n-1)}(x_n)$, where $x_n\in K'\cap(0,1)$.
For our arguments to work, the $x_n\in K'$ and $r_n$ must be chosen carefully to avoid
various potential complications. We first require $2r_n\le e^{-n^2}$
so that the intervals $f_w(U_n)$ used in the later covering estimate have diameter at most $e^{-n^2}$.

We then require that 
$f_{u_{i+1} \dots u_{|u|}}^{(n-1)}(x_n)\neq y_n$ and $f_{w_{j+1}\dots w_{|w|}}^{(n-1)}(x_n) \neq y_n$
for all $2\le i \leq |u|$ with $u_i=a_k$ and $1\leq j \leq |w|$ with $w_j=a_k$. 
This ensures that a perturbation supported sufficiently close to $y_n$ leaves
$f^{(n-1)}_{\sigma u}(x_n)$ and $f^{(n-1)}_{w}(x_n)$ unchanged even if $\sigma u$ or $w$
contain $a_k$.
Thus a bump supported sufficiently close to $y_n$ and nonzero at $y_n$ separates the two maps at $x_n$,
ruling out an exact overlap.
Concretely, we require $r_n$ to be small enough that $f_{u_{i+1}\dots
u_{|u|}}^{(n-1)}(x_n)\notin U_n$ whenever $2\le i\le |u|$ and $u_i=a_k$, and
$f_{w_{j+1}\dots w_{|w|}}^{(n-1)}(x_n)\notin U_n$ whenever $1\le j\le |w|$ and $w_j=a_k$.

For the dimension to not increase too much, we need to obtain a good 
count of the letters in a word at 
which an added map can differ from $f_v$. In particular, we choose $x_n\in K'\cap(0,1)$ so that
$f_h^{(n-1)}(y_n)\ne y_n$ for every word $h$ of length
$1\le |h|<2^nL$.
For sufficiently small $r_n$, this gives
\[
  f_h^{(n-1)}(U_n)\cap U_n=\varnothing 
\]
for all such $h$. This disjointness lets us cover the attractor using words of length $nL$ with at
most $2n$ added letters. Any other point requiring more letters in $\cA$ must therefore
be covered by an interval $f_w(U_j)$ with $|w|\le nL$ and $j>n$.

Every restriction on $x_n\in K'$ above excludes at most finitely many points.
Since $\dimH K'=s>0$, the set $K'$ is uncountable and we may choose $x_n$ satisfying all the
conditions above.
By continuity, $r_n$ can then also be chosen appropriately.
For definiteness, we also set $U_n = \varnothing$ whenever the maps already differed and we did not
need to introduce a bump function.

When a bump is needed, we take a smooth bump $b_{a_k}^{(n)}$ supported on $U_n$ with
$b_{a_k}^{(n)}(y_n)\ne0$ and scale it so that the derivative bounds in \cref{eq:difBounds} still
hold. The choice of support gives
\[
  f_u^{(n)}(x_n)-f_w^{(n)}(x_n)=b_{a_k}^{(n)}(y_n)\ne0.
\]
Additionally, we may scale the bump function so that $f_h^{(n)}(U_n)$ remains
disjoint from $U_n$ for all words $h$ with $1\le |h|<2^nL$ and such that
\[
  \|b_{a_k}^{(n)}\|_{C^n}<\min\{\delta_{n-1}/2,e^{-n^3}\}.
\]
To conclude the induction step, we now fix $0<\delta_n\le\delta_{n-1}/2$ small enough such that
replacing each $f_j^{(n)}$, $j\in\cA$, by any $g_j\colon[0,1]\to[0,1]$ with
$\|g_j-f_j^{(n)}\|_{C^1}\le\delta_n$ preserves the inequality $f_u^{(n)}(x_n)\ne f_w^{(n)}(x_n)$
and the disjointness of these images of $U_n$.
This is again possible by the `openness' of the conditions imposed above.

\subsubsection{The limiting bump function}
The series $b_k=\sum_{n\ge1}b_{a_k}^{(n)}$ converges in every $C^j$ norm. After step $n$ the
remaining bumps modify the functions by at most $\sum_{i\ge1}2^{-i}\delta_n=\delta_n$ in $C^1$.
Thus for the $n$-th pair $\{u,w\}$ the limiting maps $f_u,f_w$ still differ at $x_n\in K'$.
Since $\Phi$ contains $\Phi'$, its attractor $K$ contains $K'$, and there are no exact overlaps on $K$.
Further, we also have
\begin{equation}\label{eq:short-returns}
  f_h(U_n)\cap U_n=\varnothing
\end{equation}
for all $n\ge1$ and words with $1\le |h|<2^nL$.

\subsection{Dimension of the attractor}
\label{sec:covering}

Write $U=\bigcup_{j\ge1}U_j$. Each copy $f_a$, $a\in\cA$, of $f_v$ coincides with $f_v$ on
$[0,1]\setminus U$. Since $f_v(K)\subseteq f_{v_1}(K)$, invariance gives
\begin{equation}\label{eq:decomposition}
  K=\bigcup_{i\in\Sigma'}f_i(K)\ \cup\ \bigcup_{a\in\cA}f_a(K\cap U).
\end{equation}
We will now use \cref{eq:short-returns} to establish a more effective cover of $K$.
\begin{lemma}\label{thm:dimension-upper-bound}
  Let $q>s$. There exists $L\ge2$, depending only on $\Phi'$, $M$, and $q$, such that
  $\cH^q(K)=0$, where $K$ is the attractor of the perturbed functions constructed above.
\end{lemma}
\begin{proof}
  Since $P_{\Phi'}(q)<0$, there is $\ell\ge1$ large enough such that 
  $\sum_{u\in(\Sigma')^\ell}\|f_u'\|_\infty^q<1/4$. Thus, the contribution to the pressure by words
  solely in $\Sigma'$ is negligible.
  We set $L$ to be a large enough multiple of $\ell$ such that
  $2^{L/\ell}> 16 (\#\Sigma)^{2\ell}$ and construct the bump function as in the previous section.

  Applying \cref{eq:decomposition} inductively gives
  \begin{equation}\label{eq:cylinder-cover}
    K\subseteq
    \bigcup_{w\in(\Sigma')^{nL}}f_w(K)
    \cup
    \bigcup_{w\in\Sigma^{nL}}\Bigl(f_w(K)\cap
    \bigcap_{\substack{1\le k\le nL\\ w_k\in\cA}}f_{w_1\cdots w_k}(U)\Bigr),
  \end{equation}
  for all $n\geq 1$.
  Keeping $n$ fixed, we now show that the sets in \cref{eq:cylinder-cover} corresponding to words
  with more than $2n$ letters in $\cA$ are covered by images of the sets $U_j$ with $j>n$. Fix
  such a word $w\in\Sigma^{nL}$ and let
  \[
    x\in f_w(K)\cap\bigcap_{\substack{1\le k\le nL\\ w_k\in\cA}}f_{w_1\cdots w_k}(U).
  \]
  Let $1\le j\le n$. If $1\le k<k'\le nL$ and $k'-k<2^jL$, then
  \[
    f_{w_1\cdots w_k}(U_j)\cap f_{w_1\cdots w_{k'}}(U_j)
    =f_{w_1\cdots w_k}\bigl(U_j\cap f_{w_{k+1}\cdots w_{k'}}(U_j)\bigr)=\varnothing,
  \]
  by \cref{eq:short-returns}. Hence
  $\#\{1\le k\le nL\colon x\in f_{w_1\cdots w_k}(U_j)\}\le1+n2^{-j}$, and summing over $j$ gives
  \[
    \#\{1\le k\le nL\colon x\in f_{w_1\cdots w_k}(U_1\cup\dots\cup U_n)\}
    \le\sum_{j=1}^n(1+n2^{-j})\le2n.
  \]
  Since $w$ has more than $2n$ letters in $\cA$, there is $k$ with $w_k\in\cA$ and
  \[
    x\in f_{w_1\cdots w_k}(U)\setminus f_{w_1\cdots w_k}(U_1\cup\dots\cup U_n)
    \subseteq\bigcup_{j>n}f_{w_1\cdots w_k}(U_j).
  \]
  Writing $|w|_\cA$ for the number of letters of $w\in\Sigma^*$ that lie in $\cA$, we obtain
  \begin{equation}\label{eq:coverBound}
    K\subseteq\bigcup_{j>n}\ \bigcup_{|w|\le nL}f_w(U_j)
    \ \cup\bigcup_{\substack{w\in\Sigma^{nL}\\ |w|_\cA\le2n}}f_w([0,1]).
  \end{equation}

  Each
  $f_w(U_j)$ has diameter at most $\diam U_j\le e^{-j^2}$ and there are at most $(N+M)^{nL+1}$
  words $w$ with $|w|\le nL$, so the Hausdorff content of the first union in \cref{eq:coverBound} 
  satisfies
  \[
    \cH^q_\infty\left( \bigcup_{j>n}\ \bigcup_{|w|\le nL}f_w(U_j) \right)
    \leq
    (N+M)^{nL+1}\sum_{j>n}e^{-qj^2}. 
  \]
  This tends to zero as $n\to\infty$ since
  $\sum_{j>n}e^{-qj^2}\le e^{-qn^2}/(e^q-1)$.

  To bound the content of the second union in \cref{eq:coverBound},
  we split each $w\in\Sigma^{nL}$ into $nL/\ell$ blocks of length $\ell$.
  If $|w|_\cA\le2n$, then at most $2n$ blocks contain a letter of $\cA$, and there are at most
  $2^{nL/\ell}$ choices for the set of these blocks. Since
  \[
    \sum_{u\in\Sigma^\ell}\|f_u'\|_\infty^q\le\#\Sigma^\ell=(N+M)^\ell
    \quad\text{and}\quad
    \sum_{u\in(\Sigma')^\ell}\|f_u'\|_\infty^q<\frac14,
  \]
  the bound $\diam f_w([0,1])\le\|f_w'\|_\infty$ and submultiplicativity of $\|.\|_\infty$ give
  \begin{align*}
    \cH^q_\infty\biggl(\bigcup_{\substack{w\in\Sigma^{nL}\\ |w|_\cA\le2n}}f_w([0,1])\biggr)
    &\le\sum_{\substack{w\in\Sigma^{nL}\\ |w|_\cA\le2n}}\|f_w'\|_\infty^q\\
    &\le2^{nL/\ell}\biggl(\sum_{u\in\Sigma^\ell}\|f_u'\|_\infty^q\biggr)^{2n}
      \biggl(\sum_{u\in(\Sigma')^\ell}\|f_u'\|_\infty^q\biggr)^{nL/\ell-2n}\\
    &\le2^{nL/\ell}\bigl((N+M)^\ell\bigr)^{2n}\Bigl(\frac14\Bigr)^{nL/\ell-2n}
    =\bigl(16(N+M)^{2\ell}2^{-L/\ell}\bigr)^n,
  \end{align*}
  which tends to zero as $n\to\infty$ by the choice of $L$.
  Since $n$ was arbitrary we have $\cH^q_\infty(K)=0$, and therefore $\cH^q(K)=0$.
\end{proof}

\begin{proof}[Proof of \cref{thm:main}]
  Fix $q$ with $s<q<\min\{s+\eps,1,t_0\}$ and carry out the construction in \cref{sec:construction} 
  with the integer
  $L$ given by \cref{thm:dimension-upper-bound}. The maps added to the IFS
  are smooth perturbations of $f_v$,
  and we have shown in \cref{sec:construction} 
  that $K'\subset K$ and that $\Phi$ has no exact overlaps on $K$. The limiting
  copies lie within $\delta_0$ of $f_v$ with respect to the $C^1$ norm, so $P_\Phi(t_0)>0$ and $P_\Phi(t_0+\eps)<0$. The
  pressure is continuous and strictly decreasing, hence its zero is contained in $(t_0,t_0+\eps)$.
  By \cref{thm:dimension-upper-bound}, the dimension $t=\dimH K$ satisfies
  $t\le q<\min\{s+\eps,1,t_0\}$. Since the IFS exhibits a dimension drop without exact
  overlaps,~\cite[Theorem~4.3]{Angelevska2020} shows that
  $\cH^t(K)=0$. Finally, $s<t$ since $\cH^s(K')\in(0,\infty)$ by the strong separation condition
  and $K'\subset K$.
\end{proof}

\subsection{The construction for diagonal systems}\label{sec:diagonal}
\begin{proof}[Proof of \cref{thm:diagonal-perturbation}]
  We obtain both $\Phi$ and $\Psi$ by perturbing the same Cartesian product of
  self-similar IFSs. The idea is to remove the exact overlaps in the coordinate
  projections in two different ways. For $\Phi$ we perturb the translations,
  whereas for $\Psi$ we use the bump functions constructed in \cref{sec:construction}.

  Suppose $s+\eps<t_0<t_0+\eps<d$. Since $t_0-s<d-1$, we can choose $s_1,\dots,s_d\in(0,1)$
  with $\sum_j s_j=s$ and $s_d>t_0-d+1$, where $s_j$ is the `target' dimension of $\pi_j(K_\Psi)$.
  For $0<r<1$ set $r_j=r/j$ for $1\le j<d$ and choose $r_d<r_{d-1}$ such that
  $\phi^{t_0}(A)=\prod_j r_j^{s_j}$, where $A=\operatorname{diag}(r_1,\dots,r_d)$.
  This is possible since
  for $r_d=r/d$ we have $\phi^{t_0}(A)/\prod_j r_j^{s_j}\asymp r^{t_0-s}\to0$ as $r\to0$.
  For fixed $r$ this ratio tends to infinity as $r_d\to0$ since the exponent of $r_d$
  is $\max\{0,t_0-d+1\}-s_d<0$. Thus for sufficiently small $r$ we can choose
  $r_d\in(0,r/d)$ by continuity.

  In coordinate $j$ we take
  $N_j=\lfloor r_j^{-s_j}\rfloor+2$ increasing similarities of ratio $r_j$ with disjoint
  images of $[0,1]$ in $(0,1)$. For sufficiently small $r_j$ the dimension of the projected
  self-similar attractor is less than $s_j+\eps/d$ and remains strictly above $s_j$ even if we omit
  one similarity.

  The product system consists of $N=\prod_j N_j$ maps and has pressure $\log(N\phi^t(A))$.
  Since each $N_jr_j^{s_j}$ tends to one from above, for small $r$ we have
  \begin{equation}\label{eq:diagonal-parameters}
    N\phi^{t_0}(A)=\prod_j(N_jr_j^{s_j})>1
    \quad\text{and}\quad N\phi^{t_0+\eps}(A)\le r^\eps N\phi^{t_0}(A)<1.
  \end{equation}
  Thus the product IFS satisfies the strong separation condition and its pressure zero lies in
  $(t_0,t_0+\eps)$. Since we take all combinations of the coordinate similarities, its attractor
  is the Cartesian product of the individual self-similar sets and hence has Hausdorff dimension
  \[
    \sum_{j=1}^d\frac{\log N_j}{|\log r_j|}\in(s,s+\eps).
  \]
  However, every coordinate projection has exact overlaps.

  To obtain $\Psi$ we keep one of the $N/N_j$ copies of each similarity in coordinate $j$
  and perturb the others simultaneously. Fix $0<\delta<1$. Since the bump functions are smooth,
  we may impose the bound of \cref{sec:construction} on the $C^{\max\{n,k\}}$ norm at step $n$,
  giving a total perturbation of at most $\delta_0\le\delta r_j$ in $C^k$.
  This preserves the first-level rectangles and removes all exact overlaps in each
  coordinate projection.

  Let $E_j$ be the attractor obtained by omitting one similarity in coordinate $j$.
  Whenever a bump is needed, we may choose $x_n$ in the image of $E_j$ under the omitted
  similarity, an infinite set disjoint from $E_j$. Provided the previous bumps vanish on $E_j$,
  disjointness of the first-level intervals and injectivity give $g^{-1}(E_j)\subseteq E_j$
  for every current copy $g$. Thus $y_n\notin E_j$ and, since $E_j$ is closed, we may choose
  $U_n$ disjoint from $E_j$. It follows that $E_1\times\cdots\times E_d\subset K_\Psi$.
  Since each copy agrees with its original outside the bump supports,
  \cref{eq:decomposition} still holds in each projection. The proof of
  \cref{thm:dimension-upper-bound} therefore applies to each $K_j=\pi_j(K_\Psi)$,
  and we get
  \[
    s<\sum_j\dimH E_j\le\dimH K_\Psi\le\sum_j\dimB K_j=\sum_j\dimH K_j<s+\eps,
  \]
  using~\cite{Falconer1989} in the equality.

  Let $f_i(x)=Ax+t_i$. The derivative bounds $(1\pm\delta)r_j$ give
  $P_\Psi(t)=P_\Phi(t)+O(\delta)$, so both pressure zeros lie in
  $(t_0,t_0+\eps)$ for small $\delta$ by \cref{eq:diagonal-parameters}.
  Almost every sufficiently small perturbation of the translations avoids
  exact overlaps in every coordinate projection and, since $\|A\|<1/3$,
  gives $\dimH K_\Phi=s_0(\Phi)$ by Falconer~\cite{Falconer1988}.
  Alternatively, the translations can be perturbed arbitrarily little so that there are no exact
  overlaps in any of the projections. Rapaport's result \cite{Rapaport2026} then also gives the
  desired dimension result.
\end{proof}

\end{document}